\documentclass[10pt]{article}
\usepackage{integers}

\newtheorem{lemma2}[theorem]{Lemma}
\newtheorem{sublemma}{Lemma}[theorem]

\usepackage{booktabs,tikz,float,array}
\usetikzlibrary{positioning,arrows.meta}

\DeclareRobustCommand{\exfilled}{\tikz[baseline=-0.6ex]{\draw[red,line width=0.6pt] (0,0) circle[radius=3.2pt]; \fill (0,0) circle[radius=1.9pt];}}
\DeclareRobustCommand{\exopen}{\tikz[baseline=-0.6ex]{\draw[red,line width=0.6pt] (0,0) circle[radius=3.2pt]; \draw (0,0) circle[radius=1.9pt];}}

\usepackage{hyperref}
\usepackage{xcolor}
\hypersetup{backref=true,       
    pagebackref=true,               
    hyperindex=true,                
    colorlinks=true,                
    breaklinks=true,                
    urlcolor= red,                
    linkcolor= blue,                
    bookmarks=true,                 
    bookmarksopen=false,
    filecolor=black,
    citecolor=red,
    linkbordercolor=blue
}
\AtBeginDocument{\hypersetup{pdfborder={0 0 0}}}

\title{A Complete Classification of Boundary and\\[2pt] Interior Counts That Force Collinearity\\[2pt] in Lattice Triangles}

\author{
  {\bfseries Jonathan Sakunkoo}\\
  {\smallit Mathematical Institute, University of Oxford, Oxford, UK}\\ 
  {\tt jonathan.sakunkoo@cs.ox.ac.uk}\\[10pt] 
  {\bfseries Annabella Sakunkoo}\\
  {\smallit Stanford University Online High School, Redwood City, CA, USA}\\
  {\tt apianist@ohs.stanford.edu}\\[10pt]
  {\bfseries Dana Paquin}\\
  {\smallit Stanford University Online High School, Redwood City, CA, USA}\\ 
  {\smallit Department of Mathematics, California Polytechnic State University, San Luis Obispo, CA, USA}\\ 
  {\tt dpaquin@stanford.edu}
}

\begin{document}
\maketitle

\begin{abstract}
Draw any triangle on graph paper with each vertex lying on a lattice point; when does fixing the numbers of lattice points on its boundary, $n$, and in its interior, $k$, force all the interior points to lie on a single line? We establish the first explicit, complete classification for this question. In particular, with at least six boundary points, we prove that the answer is given by three linear relations ($n-2k\in\{2,4,6\}$) with three exceptions and one extra case. 
\end{abstract}

\section{Introduction}

A \emph{lattice point} on the coordinate plane has integers for both of its coordinates. Call a triangle a \emph{lattice triangle} $T$ when its three vertices are all lattice points. Henceforth, we let $n$ and $B(T)$ denote the number of lattice points on the boundary of a triangle $T$, including the vertices, and $k$ and $I(T)$ count those in the interior. We refer to a lattice triangle with $n$ boundary points and $k$ interior points as an $(n,k)$-triangle. By Pick's theorem~\cite{pick}, an $(n,k)$-triangle has area $k+n/2-1$; we write $D:=n+2k-2$ for twice this area. Points that lie on a single line are \emph{collinear}.

For example, the triangles with vertices $(0,0),(6,0),(1,2)$ and $(0,0),(4,0),(0,3)$ are both $(8,3)$-triangles; in the former, its three interior points all lie on $y=1$ and thus are collinear while the latter's interior points $(1,1),(2,1),(1,2)$ are not. In this way we say that this pair $(n,k)=(8,3)$ allows but does not force collinearity.

\begin{definition}
We call a pair of integers $(n,k)$ \emph{collinear-forcing} if at least one $(n,k)$-triangle exists and in \emph{every} such triangle all the interior points lie on one line. 
\end{definition}

\begin{theorem}[Main Theorem]\label{main}
For $n\ge3$ and $k\ge1$, these are all the collinear-forcing pairs.
\begin{center}
\begin{tabular}{lll}
\toprule
 & \textup{Given} & \textup{When the interior points must be collinear}\\
\midrule
\textup{(a)} & $n=3$ & $k\in\{1,2,4,7\}$\\
\textup{(b)} & $n=4$ & $k\in\{1,2,5\}$\\
\textup{(c)} & $n=5$ & \textup{Never}\\
\textup{(d)} & $n\ge6$ &
  \begin{tabular}[t]{@{}l@{}}
    $n-2k\in\{2,4,6\}$ \textup{or} $(n,k)=(9,1)$ \\
    \quad \textup{unless} $(n,k)=(8,3),(12,3),$ \textup{or} $(12,4)$
  \end{tabular}\\
\bottomrule
\end{tabular}
\end{center}
\end{theorem}
\begin{figure}[H]
\centering
\begin{tikzpicture}[x=0.29cm,y=0.36cm,font=\footnotesize]
\draw[->] (0,0)--(33,0) node[below left=2pt and -4pt] {$n$};
\draw[->] (0,0)--(0,13.3) node[left] {$k$};
\foreach \n in {3,6,10,15,20,25,30} \draw (\n,0)--(\n,-0.2) node[below] {$\n$};
\foreach \k in {3,6,9,12} \draw (0,\k)--(-0.25,\k) node[left] {$\k$};
\foreach \c in {2,4,6} \draw[black!30] (2+\c,1)--(24+\c,12);
\foreach \c in {2,4,6} \node[anchor=south,inner sep=3pt] at (24+\c,12.1) {$\c$};
\node[anchor=south east,inner sep=3pt] at (25.6,12.1) {$n-2k={}$};
\foreach \n/\k in {3/3,3/5,3/6,3/8,3/9,3/10,3/11,3/12,4/3,4/4,4/6,4/7,4/8,4/9,4/10,4/11,4/12,5/3,5/6,5/9,5/12,6/4,6/6,6/7,6/8,6/10,6/12,7/5,7/10,8/3,8/5,8/6,8/7,8/9,8/12,9/4,9/7,9/10,10/6,10/8,10/10,10/11,10/12,11/6,11/9,12/3,12/4,12/7,12/9,12/10,12/11,13/11,13/12,14/9,14/12,15/6,15/7,15/10,16/9,17/12,18/10} \draw[black!70,line width=0.4pt] (\n,\k) circle[radius=1.6pt];
\foreach \n/\k in {3/1,3/2,3/4,3/7,4/1,4/2,4/5,6/1,6/2,8/1,8/2,9/1,10/2,10/3,10/4,12/5,14/4,14/5,14/6,16/5,16/6,16/7,18/6,18/7,18/8,20/7,20/8,20/9,22/8,22/9,22/10,24/9,24/10,24/11,26/10,26/11,26/12,28/11,28/12,30/12} \fill (\n,\k) circle[radius=1.9pt];
\foreach \n/\k in {9/1,8/3,12/3,12/4} \draw[red,line width=0.6pt] (\n,\k) circle[radius=3.2pt];
\end{tikzpicture}
\caption{Classification for $k\le12$. $\bullet$: collinear-forcing pairs; $\circ$: pairs for which some triangle exists but collinearity is not forced; blank positions: no triangle has these counts. \exfilled/\exopen: Circled in red are the four exceptions to the pattern. This visual illustrates the results in the theorem and is not part of the proof.}
\label{levelsfig}
\end{figure}
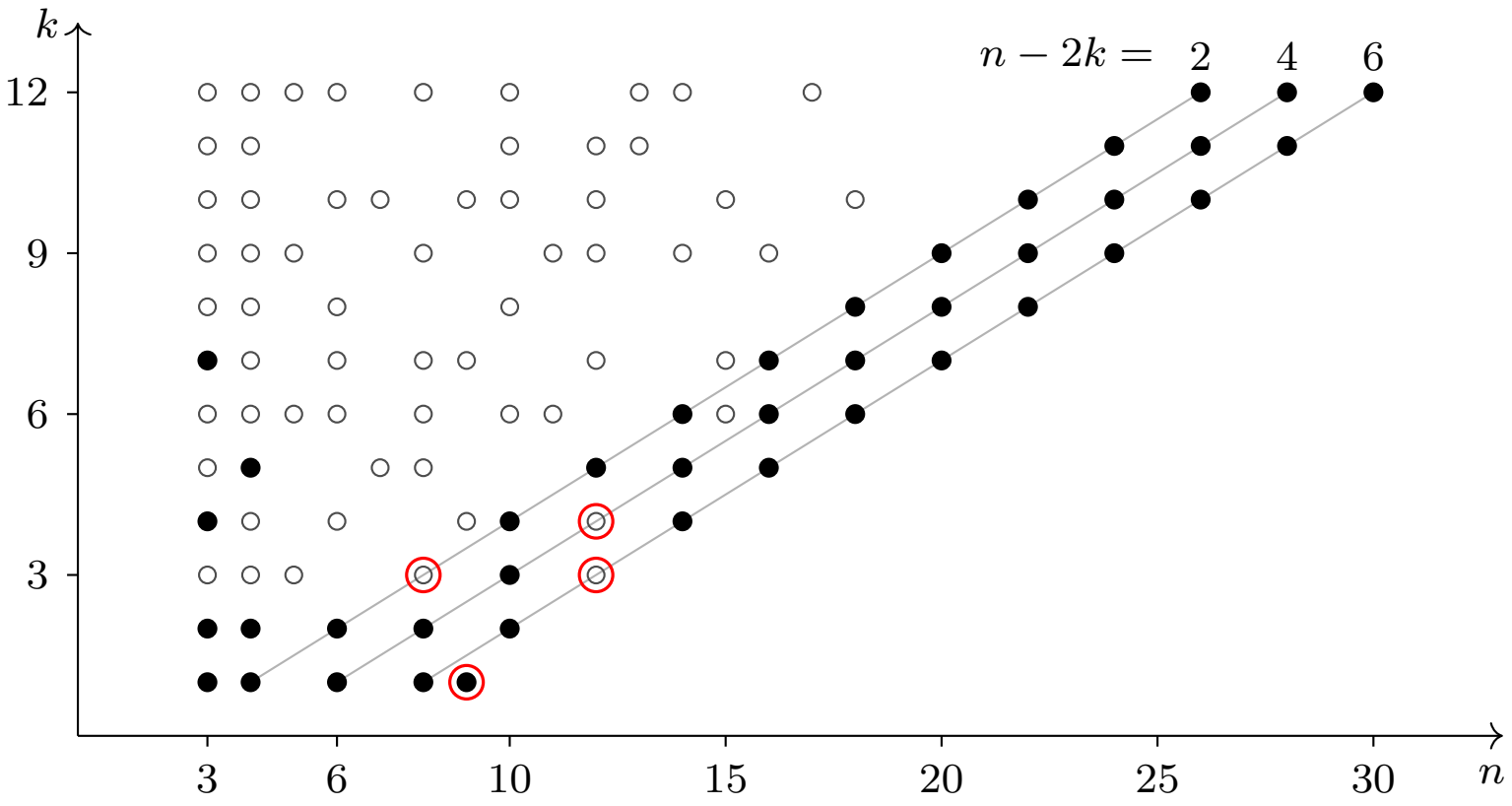

For $n\ge6$, the dots are the pairs on the three lines $n-2k=2,4,6$, with four exceptions, circled in red: $(9,1)$ is a dot but lies on none of the lines, while $(8,3)$, $(12,3)$ and $(12,4)$ lie on the lines but are not dots.

We note that the line $n-2k=6$ is the extremal line of Scott's inequality~\cite[p.~396]{scott}: a convex lattice polygon with $k\ge2$ interior points has at most $2k+6$ boundary points. Furthermore, the extra case $(9,1)$ is precisely Scott's exception, the triangle with vertices $(0,0),(3,0),(0,3)$, which is, up to equivalence, the only convex lattice polygon with $n=2k+7$ (see also Haase and Schicho~\cite{hs}). A set of one or two points is always collinear, so for $k\le2$ the question is only which triangles exist; the real content of (d) is the case $k\ge3$.

Li and Paquin~\cite[Theorems~3.5 and~4.3]{lp} proved (a), the case $n=3$. Our earlier paper~\cite[Theorems~1 and~2]{s45} proved (b) and (c), the cases $n=4$ and $n=5$, and asked what happens for every $n$. We prove (d), the case $n\ge6$, which completes the answer.

For an edge of a lattice triangle, its \emph{lattice length} is the number of equal steps between consecutive lattice points along it, and the \emph{lattice height} over the edge is the number of steps from the edge to the opposite vertex, counted in lattice lines parallel to the edge; both are made precise below. 

\medskip
\noindent\textbf{Proof outline.} Fix $n\ge6$ and $k\ge1$. We sort triangles by their lattice heights over the three edges. Part (d) follows from these four facts. 
\begin{center}
\renewcommand{\arraystretch}{1.2}
\makebox[\textwidth][c]{
\begin{tabular}{@{}l >{\raggedright\arraybackslash}p{12.2cm} r@{}}
\toprule
\multicolumn{3}{@{}l}{\textit{Forward direction}}\\
\textbf{(F)} & If $(n,k)$ is collinear-forcing, then $n-2k\in\{2,4,6\}$ or $(n,k)=(9,1)$. & \small(Lemma \ref{tall})\\
\textbf{(F$'$)} & $(8,3)$, $(12,3)$ and $(12,4)$ are not collinear-forcing. & \\
\addlinespace[4pt]
\multicolumn{3}{@{}l}{\textit{Reverse direction}}\\
\textbf{(R)} & If $n-2k\in\{2,4,6\}$ and $(n,k)$ is not $(8,3)$, $(12,3)$ or $(12,4)$, then $(n,k)$ is collinear-forcing. & \small(Lemma \ref{lev})\\
\textbf{(R$'$)} & $(9,1)$ is collinear-forcing. & \\
\bottomrule
\end{tabular}
}
\end{center}
We prove (F) in Section 3 and (R) in Section 4. Section 5 illustrates how all facts combine to give (d). We employ two useful tools: Lemma \ref{nf}, a normal form that brings any triangle to a simple triangle $\triangle(g,a,b)$ while preserving properties we care about, which shows that results proved for $\triangle(g,a,b)$ hold for every equivalent triangle; and a count of the lattice points in the two lowest rows of $\triangle(g,a,b)$, which is the key step in Lemma \ref{len3}.

\section{Putting any edge along the bottom}
Every argument below works with triangles in one simple form. As Lemma \ref{nf} puts any triangle into this form with any chosen edge as base and preserves the counts, the lattice lengths, and collinearity, what we prove for this form holds for every equivalent triangle.

Let $\Delta x$ and $\Delta y$ be the horizontal and vertical changes along an edge. Their greatest common divisor $g=\gcd(|\Delta x|,|\Delta y|)$ counts the number of equal spaces or steps which lie between consecutive lattice points; we call this the \emph{lattice length} of the edge. Equivalently, it is one fewer than the number of lattice points on the edge so that the edge contains precisely $g+1$ lattice points.

Let $\triangle(g,a,b)$ denote the triangle with vertices $(0,0),(g,0),(a,b)$ and height $b>0$. For $g=1$ this is the canonical triangle of our earlier paper~\cite{s45}. Twice its area is $gb$, so for an $(n,k)$-triangle in this form $gb=D=n+2k-2$: this link between the counts and the shape drives every argument below.

\begin{lemma2}[Choosing the base]\label{nf}
Using any edge as base, we can get $\triangle(g,a,b)$ with $0\le a<b$ and $gb=D$ while keeping both counts and collinearity. The other two lattice lengths are $\gcd(a,b)$ and $\gcd(a-g,b)$.
\end{lemma2}
\begin{proof}
First move one endpoint to $(0,0)$ and reflect so both coordinates of the other are nonnegative. Subtract the smaller from the larger (either if equal) until one is zero. For example, $(6,4)$ becomes $(2,4)$, then $(2,2)$, then $(2,0)$. Subtraction keeps the gcd, so the remaining number is $g$.

Apply each step to \emph{every} point $(x,y)$. Subtracting $y$ from $x$ slides row $y$ sideways by $y$ units. This is a \emph{shear}. These reversible steps keep lattice points on the lattice and lines straight, preserving counts, lattice lengths and collinearity~\cite[Lemmas~2.1--2.3]{lp}. Swap axes and reflect as needed to put the base along the $x$-axis from 0 to $g$ and the third vertex above it. Adding $y$ to $x$ or subtracting it moves that vertex sideways by $b$ without moving the base. Repeat until $0\le a<b$. Twice the area is $gb=D$.
\end{proof}
We call two triangles \emph{equivalent} if shears, reflections and translations take one to the other: they then have the same counts, lattice lengths, and, in particular, the same answer to our question. 

For an edge of lattice length $g$, we call $b=D/g$ the \emph{lattice height} over that edge: the opposite vertex lies on the $b$-th lattice line parallel to the edge, counting from the edge, and $b$ is the height of the triangle $\triangle(g,a,b)$ that Lemma \ref{nf} gives with this edge as the base. It does not depend on the choices made in Lemma \ref{nf}, since $D$ and $g$ do not change, and it is a whole number. While the lattice height over an edge is \emph{not} always the same as the Euclidean altitude of the original triangle (since shears can change Euclidean lengths), it is always equal to the Euclidean altitude of the transformed triangle with said edge as the base.

\section{All $n\ge6$ collinear-forcing $(n,k)$ satisfy our criteria: Fact (F)}
In this section we prove (F).

\begin{lemma2}[Fact (F)]\label{tall}
Let $n\ge6$ and $k\ge1$. If $(n,k)$ is collinear-forcing, then $n-2k\in\{2,4,6\}$ or $(n,k)=(9,1)$.
\end{lemma2}
\begin{proof}
Suppose $(n,k)$ is collinear-forcing. Then, an $(n,k)$-triangle $T$ exists with all of its interior points collinear. A lattice height of $1$ anywhere would leave no room for interior points, so our assumption $k\ge1$ implies that all lattice heights are at least $2$.

\begin{itemize}
    \item If some edge has lattice height $2$, $n-2k$ must be $2$, $4$, or $6$ (Lemma \ref{h2}).
    \item Otherwise, every edge has lattice height at least $3$.
    \begin{itemize}
        \item If no edge's lattice length is more than $2$, the interior points of such a triangle are not collinear (Lemma \ref{len2}), a contradiction.
        \item Even if there is some edge with lattice length more than $2$, the triangle still has non-collinear interior points unless it is $\triangle(3,0,3)$ (Lemma \ref{len3}).
    \end{itemize}
\end{itemize}

Altogether, these results imply that for any $(n,k)$-triangle with collinear interior points, $(n,k)$ satisfies $n-2k\in\{2,4,6\}$ or the triangle is equivalent to $\triangle(3,0,3)$. It follows that if $(n,k)$ is collinear-forcing, then $(n,k)$ satisfies $n-2k\in\{2,4,6\}$ or $(n,k)=(9,1)$ (corresponding to $\triangle(3,0,3)$); this proves Lemma 3.
\end{proof}

We now prove Lemmas~\ref{h2}, \ref{len2} and~\ref{len3}.

\begin{sublemma}[Lattice height 2]\label{h2}
If some edge of an $(n,k)$-triangle $T$ has lattice height 2, then $n-2k\in\{2,4,6\}$.
\end{sublemma}
\begin{proof}
Putting that edge along the bottom (Lemma \ref{nf}), $T$ is $\triangle(g,a,2)$ with $g=D/2$. The other two edges each rise by 2, so their lattice lengths $s,t$, which are $\gcd(|\Delta x|,2)$, are 1 or 2. Combining $n=D/2+s+t$ with $D=n+2k-2$ gives $n-2k=2(s+t)-2$, which is 2, 4 or 6.
\end{proof}

\begin{sublemma}[All lattice lengths at most 2]\label{len2}
Let $n\ge6$ and $k\ge1$. If all three lattice lengths of an $(n,k)$-triangle $T$ are at most 2, then the interior points of $T$ are not collinear.
\end{sublemma}
\begin{proof}
Due to our assumption that $n\ge6$ and the fact that $n$ is equal to the sum of the lattice lengths, all lattice lengths must be $2$.

Without loss of generality, we first move one vertex to the origin. Then, every vertex has even coordinates, so by scaling $T$ down by a factor of $2$ we obtain a lattice triangle $T'$ with vertices $O$, $A$, and $B$. Each edge of $T'$ has lattice length 1, so $T'$ has 3 boundary points. Letting $k'$ be its number of interior points, Pick's theorem gives its area as $k'+1/2$. Thus, since the area of $T$ is four times as large, $k+2=D/2=4(k'+1/2)\implies k=4k'$; further, $k\ge1\implies k'\ge1$. We can thus choose an interior lattice point $P$ of $T'$. The points $P$, $P+A$, $P+B$ are lattice points inside $T$ which form a translated copy of triangle $OAB$, which is, in particular, nondegenerate - so they are not collinear.

\begin{figure}[htbp]
\centering
\begin{tikzpicture}[scale=.95,every node/.style={font=\small}]
    \coordinate (O) at (0,0); \coordinate (A) at (3,1); \coordinate (B) at (1,3);
    \coordinate (AA) at (6,2); \coordinate (BB) at (2,6);
    \coordinate (P) at (1,1); \coordinate (PA) at (4,2); \coordinate (PB) at (2,4);
    \fill[gray!5] (O)--(AA)--(BB)--cycle;
    \fill[blue!10] (O)--(A)--(B)--cycle;
    \fill[red!9] (P)--(PA)--(PB)--cycle;
    \foreach \x in {0,...,7} \foreach \y in {0,...,7}
        \fill[black!25] (\x,\y) circle (.65pt);
    \draw[blue!65!black,line width=.9pt] (O)--(A)--(B)--cycle;
    \draw[black!85,line width=1pt] (O)--(AA)--(BB)--cycle;
    \draw[red!75!black,line width=.9pt] (P)--(PA)--(PB)--cycle;
    \foreach \v in {O,A,B,AA,BB} \node[circle,fill=black!85,inner sep=1.8pt] at (\v) {};
    \foreach \v in {P,PA,PB} \node[circle,fill=red!75!black,inner sep=2.3pt] at (\v) {};
    \node[below left] at (O) {$O$}; \node[below] at (A) {$A$}; \node[left] at (B) {$B$};
    \node[right] at (AA) {$2A$}; \node[above] at (BB) {$2B$};
    \node[red!75!black,above left] at (P) {$P$};
    \node[red!75!black,right] at (PA) {$P+A$};
    \node[red!75!black,above right] at (PB) {$P+B$};
    \node[blue!65!black, above left] at (0.5,1.5) {$T'$}; \node[black!85, above right] at (4,4) {$T$};
\end{tikzpicture}
\caption{The triangles $T$, $T'=\triangle OAB$, and $P+T'$. The points $P$, $P+A$, and $P+B$ form the vertices of the nondegenerate $P+T'\subseteq\operatorname{int}(T)$, and thus are not collinear.}
\label{fig:lattice-length-two}
\end{figure}
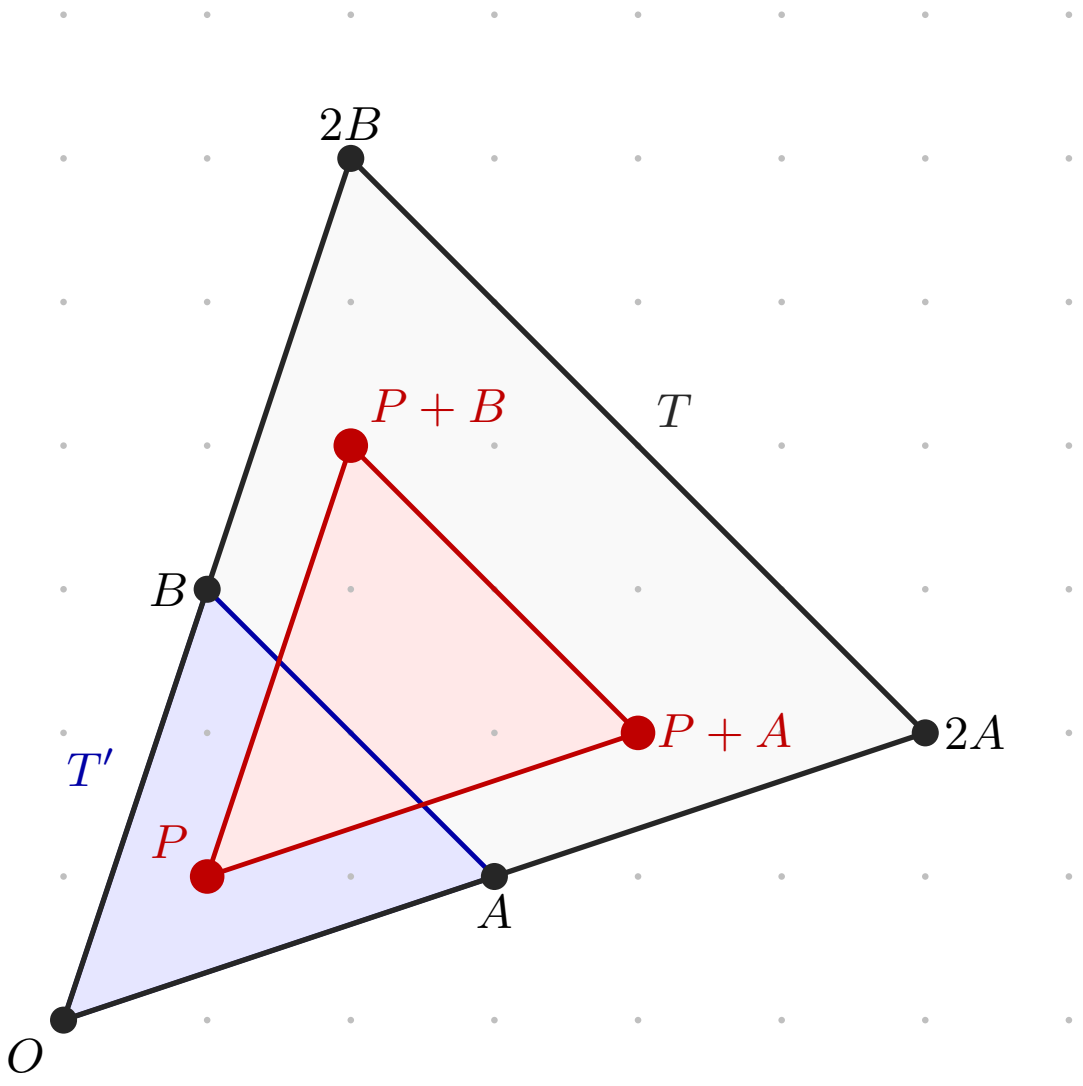
\end{proof}

For Lemma \ref{len3}, the key observation is that two rows of interior points already rule out collinearity, so we first measure the rows of $\triangle(g,a,b)$.

In $\triangle(g,a,b)$ the base has length $g$ and the top corner is $b$ rows above it. At height $y$, the smaller triangle above that row has height $b-y$. By similar triangles, the row has length \[L_y:=g\left(1-\frac yb\right).\] 
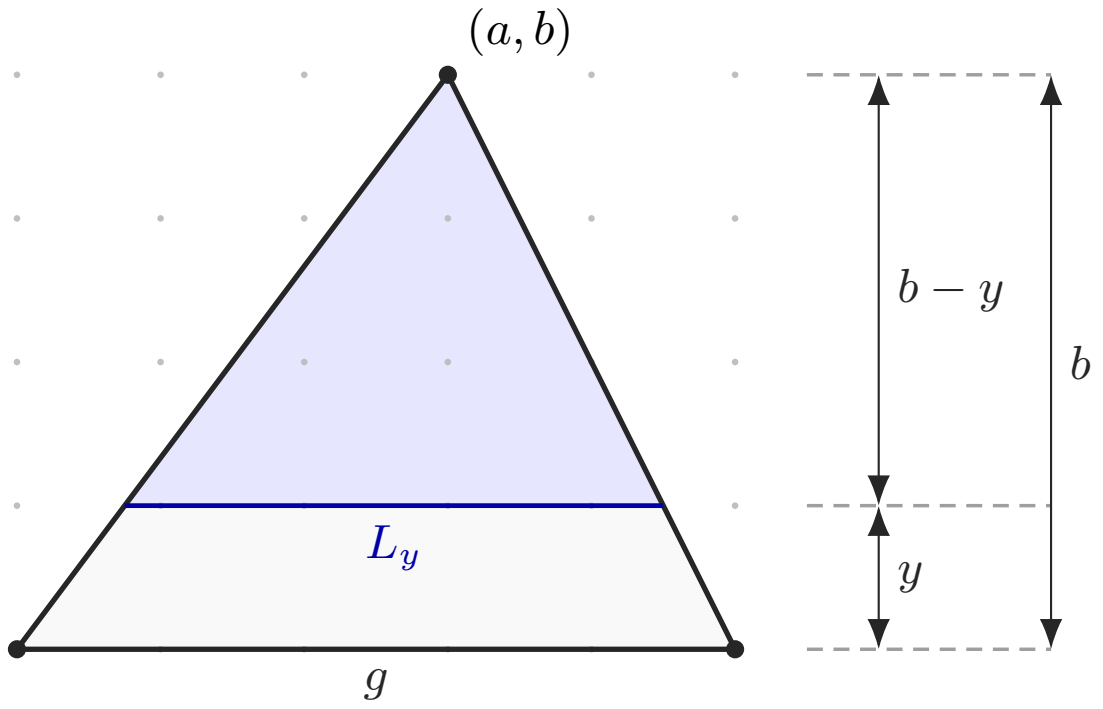
\begin{figure}[ht]
\centering
\begin{tikzpicture}[scale=.95,every node/.style={font=\small},>={Latex[length=2mm,width=1.5mm]}]
    \fill[gray!5] (0,0)--(5,0)--(3,4)--cycle;
    \fill[blue!10] (.75,1)--(4.5,1)--(3,4)--cycle;
    \foreach \x in {0,...,5} \foreach \y in {0,...,4}
        \fill[black!25] (\x,\y) circle (.65pt);
    \foreach \y in {0,1,4}
        \draw[gray!75,densely dashed,line width=.65pt] (5.5,\y)--(7.2,\y);
    \draw[black!85,line width=1pt] (0,0)--node[below]{$g$}(5,0)--(3,4)--cycle;
    \draw[blue!65!black,line width=.9pt] (.75,1)--node[below]{$L_y$}(4.5,1);
    \foreach \p in {(0,0),(5,0),(3,4)}
        \fill[black!85] \p circle (1.8pt);
    \node[above right] at (3,4) {$(a,b)$};
    \draw[<->,black!85] (6,0)--node[right]{$y$}(6,1);
    \draw[<->,black!85] (6,1)--node[right]{$b-y$}(6,4);
    \draw[<->,black!85] (7.2,0)--node[right]{$b$}(7.2,4);
\end{tikzpicture}
\caption{The row of $\triangle(g,a,b)$ at height $y$. The blue shaded triangle above has height $b-y$ and is similar to the whole triangle, so $L_y/g=(b-y)/b$.}
\label{fig:row-length}
\end{figure}

We count only points strictly between the ends of the row. Then, a row longer than $2$ contains at least $2$ lattice points, and a row longer than $1$ contains at least $1$. If $b=1$ there are no rows inside, so an edge of lattice height 1 leaves no interior points. If $b=2$ the only interior row is at $y=1$, so with an edge of lattice height 2 all interior points must be on one line. We use these two facts in the proofs of (F) and (R).

\begin{sublemma}[Some lattice length at least 3]\label{len3}
If every lattice height of a lattice triangle $T$ is at least 3 and some edge has lattice length at least 3, then either $T$ is equivalent to $\triangle(3,0,3)$, or the interior points of $T$ are not collinear.
\end{sublemma}
\begin{proof}
Put that edge along the bottom, so that $T$ is $\triangle(g,a,b)$ with $0\le a<b$ (Lemma \ref{nf}). Its lattice height $b$ is at least 3, so both $g$ and $b$ are at least 3.

First, two points on row 1 fix a horizontal line which a point on row 2 must miss; thus, at least two points on row 1 along with at least one point on row 2 implies noncollinearity.

We observe that $L_1=g(1-1/b)$ and $L_2=g(1-2/b)$ are both increasing in both $g$ and $b$. Noting that the lengths $(L_1,L_2)$ of $(g,b)=(4,3)$ and $(3,4)$ are $(8/3,4/3)$ and $(9/4,3/2)$, respectively, suppose $(g,b)\ge(4,3)$ with componentwise inequality. Then $(L_1,L_2)\ge(8/3,4/3)>(2,1)$. Similarly, $(g,b)\ge(3,4)\implies(L_1,L_2)\ge(9/4,3/2)>(2,1)$, so it follows that if $(g,b)\ge(4,3)$ or $(g,b)\ge(3,4)$, then $L_1>2$ and $L_2>1$. Then there are at least two points on row 1 and at least one point on row 2.

Having considered $(g,b)\ge(4,3)$ and $(g,b)\ge(3,4)$, only $(3,3)$ remains. We need only consider $0\le a<3$ by assumption. For $a=0$, $\triangle(3,0,3)$ has only one interior point, which is trivially collinear. For $a=1$ and $2$, row 1 contains the two points $(1,1)$ and $(2,1)$ while row 2 contains $(1,2)$ when $a=1$ and $(2,2)$ when $a=2$.

So $T$ is equivalent to $\triangle(3,0,3)$ or its interior points are not collinear.
\end{proof}

\section{Pairs satisfying our criteria are collinear-forcing: Fact (R)}

We defer the proof of (R), which depends mainly on the following lemma, to the end of this section.

\begin{lemma2}[All lattice heights at least 3 on the lines]\label{lev}
Let $k\ge3$ and $n-2k=2,4$ or $6$. If every lattice height of an $(n,k)$-triangle $T$ is at least 3, then $T$ is equivalent to $\triangle(4,0,3)$, $\triangle(6,0,3)$ or $\triangle(4,0,4)$.
\end{lemma2}
\begin{proof}
Write $n-2k=2j$ with $j\in\{1,2,3\}$. Then $n=2k+2j\ge8$, and by Pick's theorem $D=n+2k-2=2n-2j-2$. Let $g_1\ge g_2\ge g_3$ be the lattice lengths of the edges, so $g_1+g_2+g_3=n$. The proof is composed of three steps.

\emph{Step 1.} We show $D=g_1g_2$. Put the edge of lattice length $g_1$ along the bottom, so that $T=\triangle(g_1,a,b)$ with $0\le a<b$ and $b=D/g_1\ge3$. The other two lattice lengths, $\gcd(a,b)$ and $\gcd(a-g_1,b)$ (which are $g_2$ and $g_3$ in some order), both divide $b$, so in particular $b=cg_2$ for a positive integer $c$. If $c\ge2$, then
\[2g_1g_2\le D=2(g_1+g_2+g_3)-2j-2\le2g_1+4g_2-4;\]
this rearranges to $(g_1-2)(g_2-1)\le0$, which cannot happen: $g_1\ge n/3>2$, and $g_2=1$ would force $g_3=1$ and $D=2g_1+2-2j\le2g_1$, a lattice height of at most 2. So $c$ must be $1$, that is, $b=g_2$ and $D=g_1g_2$.

\emph{Step 2: $T$ is a right triangle.} One of the two non-base edges has lattice length $g_2=b$. If it is the edge from the origin to $(a,b)$, recalling that the lattice length of this edge is $\gcd(a,b)$, we must have $b\mid\gcd(a,b)\implies b\mid a\implies a=0$, with the final conclusion following from the assumption $a<b$. Otherwise, $b\mid\gcd(a-g_1,b)\implies b\mid a-g_1$; reflecting in the line $x=g_1/2$ and shearing again yields an equivalent triangle with $a=0$. So $T$ is equivalent to $\triangle(g_1,0,g_2)$, whose third lattice length is $g_3=\gcd(g_1,g_2)$.

\emph{Step 3: a short list.} Substituting $D=g_1g_2$ into $D=2(g_1+g_2+g_3)-2j-2$ and rearranging gives
\[(g_1-2)(g_2-2)=2(g_3+1-j).\]
Let $u:=g_1-2$ and $v:=g_2-2$ so that $u\ge v\ge1$ (since $g_2=b\ge3$). As $j\ge1$ and $g_3\le g_2=v+2$, the right side is at most $2(v+2)$; it then follows that $uv\le 2v+4$, that is, $u\le2+4/v$. Together with $u\ge v$, solving $v\le2+4/v$ yields $v\le3$ for integral $v$.

\vskip 5pt
\noindent
{\tt Case 1.} If $v=1$, then $1\le u\le2+4/1=6$. This yields \\$\color{white}{\verb!Case 1. !}\color{black}(g_1,g_2)\in\{(3,3),(4,3),(5,3),(6,3),(7,3),(8,3)\}$.
\vskip 5pt
\noindent
{\tt Case 2.} If $v=2$, then $2\le u\le2+4/2=4$. This yields \\$\color{white}{\verb!Case 2. !}\color{black}(g_1,g_2)\in\{(4,4),(5,4),(6,4)\}$.
\vskip 5pt
\noindent
{\tt Case 3.} If $v=3$, then $3\le u\le2+4/3$; as $u$ must be an integer, this forces $u=3$. This yields $(g_1,g_2)=(5,5)$.

However, the left side $uv=(g_1-2)(g_2-2)$ must be even as the right hand side certainly is, and also $j=g_3+1-uv/2$ must be one of $\{1,2,3\}$; thus, we can rule out the following pairs. \begin{center}\makebox[\textwidth][c]{$\begin{array}{lcccccccccc}
\hline(g_1,g_2) & \color{red}(3,3) & (4,3) & \color{red}(5,3) & (6,3) & \color{red}(7,3) & \color{red}(8,3) & (4,4) & \color{red}(5,4) & \color{red}(6,4) & \color{red}(5,5)\\
uv & \color{red}1 & 2 & \color{red}3 & 4 & \color{red}5 & 6 & 4 & 6 & 8 & \color{red}9\\
\gcd(g_1,g_2) &-& 1&- & 3&- & 1 & 4 & 1 & 2&-\\
j &-& 1 &-& 2 &-& \color{red}-1 & 3 & \color{red}-1 & \color{red}-1&-\\
\hline
\end{array}$}
\end{center}
Only $(4,3)$, $(6,3)$ and $(4,4)$ are left. So $T$ is equivalent to $\triangle(4,0,3)$, $\triangle(6,0,3)$ or $\triangle(4,0,4)$, with $(n,k)=(8,3)$, $(12,4)$ or $(12,3)$.
\end{proof}

\noindent\textit{Proof of (R).} Recall the statement of (R): if $n-2k\in\{2,4,6\}$ with $(n,k)$ not $(8,3)$, $(12,3)$ or $(12,4)$, then $(n,k)$ is collinear-forcing. Let $(n,k)$ be as in the premise. There are two parts to being collinear-forcing: that an $(n,k)$-triangle exists in the first place, and that all $(n,k)$-triangles have collinear interior points.

\emph{Existence.} Write $n=2k+2j$, where $j\in\{1,2,3\}$. Take the triangle $\triangle(k+n/2-1,a,2)$ with $a=1$ for $j=1$ and $a=0$ otherwise: for $j=1,2,3$, the non-base lattice lengths are $(1,1),(2,1),(2,2)$ in that order. This gives $2k+2j=n$ boundary points and, since $2g=n+2k-2$, exactly $k$ points inside. So an $(n,k)$-triangle exists.

\emph{Collinearity.} Suppose some $(n,k)$-triangle $T$ has non-collinear interior points. Then $k\ge3$, since one or two points are always collinear, and $T$ has no lattice height 1 or 2, since those would leave no interior points or put them all on one row. So every lattice height of $T$ is at least 3, and by Lemma \ref{lev}, $(n,k)$ is $(8,3)$, $(12,4)$ or $(12,3)$, a contradiction. So $(n,k)$ is collinear-forcing.

\section{Facts (F$'$) and (R$'$) and the proof of (d)}
\noindent\textit{Fact (F$'$).} The right triangles $\triangle(4,0,3)$, $\triangle(6,0,3)$ and $\triangle(4,0,4)$ are $(8,3)$-, $(12,4)$- and $(12,3)$-triangles, respectively. In each, $(1,1),(2,1),(1,2)$ lie inside; these points are not collinear, so these pairs are not collinear-forcing.

\noindent\textit{Fact (R$'$).} The triangle $\triangle(3,0,3)$ is a $(9,1)$-triangle, so at least one exists. Every $(9,1)$-triangle has a single interior point by definition, which is trivially collinear.

\noindent\textit{Proof of (d).} Write $(\ast)$ for the condition in (d): $(n,k)=(9,1)$, or $n-2k\in\{2,4,6\}$ and $(n,k)$ is not $(8,3)$, $(12,3)$ or $(12,4)$. Together, (F) and (F$'$) show that if $(n,k)$ is collinear-forcing, then $(\ast)$ holds. Together, (R) and (R$'$) show that if $(\ast)$ holds, then $(n,k)$ is collinear-forcing. Thus $(n,k)$ is collinear-forcing if and only if $(\ast)$ holds. \qed



\begin{thebibliography}{1}

\bibitem{hs} C.~Haase, J.~Schicho. Lattice polygons and the number $2i+7$. The American Mathematical Monthly 116 (2009), no.~2, 151--165. doi:10.1080/00029890.2009.11920922; arXiv:math/0406224.
\bibitem{lp} E.~Li, D.~Paquin. On lattice triangles satisfying $B(T)=3$ with collinear interior lattice points. Notes on Number Theory and Discrete Mathematics, to appear; arXiv:2501.15009, 2025. 
\bibitem{pick} G.~Pick. Geometrisches zur Zahlenlehre. Sitzungsberichte des deutschen naturwissenschaftlich-medicinischen Vereines f\"ur B\"ohmen ``Lotos'' in Prag, Neue Folge 19 (1899), 311--319.
\bibitem{s45} J.~Sakunkoo, A.~Sakunkoo, D.~Paquin. Collinear interior lattice points in triangles satisfying $B(T)\in\{4,5\}$. arXiv:2608.00889, 2026.
\bibitem{scott} P.~R.~Scott. On convex lattice polygons. Bulletin of the Australian Mathematical Society 15 (1976), no.~3, 395--399. doi:10.1017/S0004972700022826.
\end{thebibliography}
\end{document}